\documentclass[11pt,a4paper]{article}

\usepackage[utf8]{inputenc}
\usepackage[T1]{fontenc}
\usepackage[english]{babel}
\usepackage{amsmath,amssymb,amsthm,bm}
\usepackage{mathtools}
\usepackage{geometry}
\usepackage{upgreek}

\usepackage{cite}

\usepackage[matrix,arrow,curve]{xy}

\newtheorem{theorem}{Theorem}
\newtheorem{proposition}{Proposition}
\newtheorem{corollary}{Corollary}

\theoremstyle{definition}
\newtheorem{definition}{Definition}
\newtheorem{remark}{Remark}

\renewcommand{\bm}{\boldsymbol}
\newcommand{\scc}{\bm\upbeta}

\title{Generalized Ultralimits and Their Applications in the Theory of Ultrafilters}
\author{N.\,L.~Polyakov, \\HSE University}
\date{}

\begin{document}
	\maketitle
	
	\noindent UDC 510.67 + 519.6 + 510.227 + 512.56

	
	\begin{abstract}
We give a model-theoretic definition of a generalized ultralimit and show that it has a set-theoretic description that does not use model-theoretic notions. Using this description, we generalize the previously obtained model-theoretic characterization of the Comfort preorder on $\scc\omega$. Next, we describe the structure of generalized ultrapowers of rank $\omega$ built from the full model on a countable set with respect to a selective ultrafilter $\mathfrak u$.

	\end{abstract}

\section{Introduction}

The notion of an ultralimit, introduced in \cite{Kochen1961}, combines the ideas of an ultrapower and of the union of elementary chains. Ultralimits of a model $\mathfrak M$ of rank $\alpha$ are constructed by recursion: at successor steps $\gamma+1$ the ultrapower operation with respect to ultrafilters $\mathfrak u_\gamma$ (generally speaking, distinct) is applied, while at limit steps the direct limit operation is applied
over the system of \textit{natural} maps that are generated by diagonal embeddings. However, in some cases (see, e.g.,~\cite{PolyakovSaveliev2025}) a modification of this notion turns out to be more convenient, in which diagonal embeddings are replaced by other maps with suitable properties. In the situation where all ultrafilters $\mathfrak u_\gamma$ are the same, some systems of such maps arise quite naturally. In the present paper we give a model-theoretic
definition of a generalized ultralimit that does not depend on the particular
way the system of maps is constructed, and we show that it
admits a ``pure'' set-theoretic description (i.e., one that does not use model-theoretic notions). As a corollary, we obtain a generalization of the model-theoretic characterization of the Comfort preorder from \cite{PolyakovSaveliev2025}. Next, we describe the structure of generalized ultrapowers of rank $\omega$ built from the full model on a countable set w.r.t. a selective ultrafilter $\mathfrak u$.

\section{Main definition}
First we recall some definitions related to direct systems and ultrafilters. In the cases where we speak about models, we restrict ourselves to models in signatures without function symbols (this suffices for all subsequent arguments). Next we give the model-theoretic definition of a generalized ultralimit.
\subsection{Direct systems and direct limits}
\par A \textit{directed set} is a pair $(I, \leq)$, where $I$ is a set and $\leq$ is a reflexive and transitive binary relation on $I$ satisfying the condition: for any $i, j\in I$ there exists  $k\in I$ such that $i\leq k$ and $j\leq k$.
A \textit{direct system} (of sets) over a directed set (of indices)
$\mathcal I=(I,\leq)$ is a pair of families
$\bigl(\{M_i\}_{i\in I},\{f_{ij}\}_{i\leq j\in I}\bigr)$, where $M_i$
are sets and $f_{ij}\colon M_i\to M_j$ are functions satisfying the conditions: for all $i\leq j\leq k\in I$
\begin{enumerate}
	\item $f_{ii}$ is the identity map,
	\item $f_{ik}=f_{jk}\circ f_{ij}$.
\end{enumerate}
\par The \textit{direct limit} $\lim D$ of a direct system $D$ is the
quotient set of the disjoint union $\coprod_{i\in I}M_i$ by the
equivalence relation $\approx_D$: for any $x\in M_i$, $y\in M_j$
$$
x\approx_D y \;\Leftrightarrow\;
(\exists k\in I)\;\; i\leq k \wedge j\leq k \wedge f_{ik}(x)=f_{jk}(y)
$$
(without fear of confusion, here and below we identify the elements of sets $M_i$, $i\in I$, with the corresponding elements of the disjoint union $\coprod_{i\in I}M_i$). For each index $i\in I$ the map $f_{iI}: M_i\to \lim D$ defined by letting $f(x)=[x]_{\approx_D}$ is called \textit{canonical}. It is easy to check that for all $i\leq j\in I$ the following diagram commutes:
$$
\xymatrix{
	&\lim D&
	\\
	M_i\ar[rr]^{f_{ij}}\ar[ur]^{f_{iI}}&&M_j\ar[ul]_{f_{jI}}
}
$$
\par A \textit{direct system of models} (of signature $\sigma$) is a pair
$\mathfrak D=\bigl(\{\mathfrak M_i\}_{i\in I},\{f_{ij}\}_{i\leq j\in I}\bigr)$,
where $\mathfrak M_i$ are models of signature $\sigma$ with the universes $M_i$,
and $D=\bigl(\{M_i\},\{f_{ij}\}\bigr)$ is a direct system of sets. If, moreover, all functions $f_{ij}$, $i\leq j\in I$, are homomorphisms (embeddings, elementary embeddings), then $\mathfrak D$ is called a direct system of homomorphisms (respectively, embeddings, elementary embeddings). 
If $\sigma$ contains no function symbols, then for each direct system of models~$\mathfrak D$ of signature $\sigma$ the set
$\lim D$ is canonically enriched to a model $\lim\mathfrak D$ in the same signature $\sigma$: for any $n$-ary predicate symbol from $\sigma$ and elements $\bm x_1, \bm x_2, \ldots, \bm x_n$ of $\coprod_{i\in I}M_i$, the condition
$
\lim\mathfrak D\models P(\bm x_1, \bm x_2, \ldots, \bm x_n)
$
holds if and only if $
\mathfrak M_k\models P(x_1,  x_2, \ldots,  x_n) 
$ for some $k\in I$ and $x_1\in \bm x_1\cap M_k$, $x_2\in \bm x_2\cap M_k$, \dots, $x_n\in \bm x_n\cap M_k$. If $\mathfrak D=\bigl(\{\mathfrak M_i\}_{i\in I},\{f_{ij}\}_{i\leq j\in I}\bigr)$ is a system of homomorphisms (embeddings, elementary embeddings), then all canonical maps $f_{iI}$, $i\in I$, are also homomorphisms (respectively, embeddings, elementary embeddings).
\par Detailed information on direct limits can be found in \cite{Fittler} and \cite{Eklof}. A category-theoretic approach to direct limits is presented, e.g., in \cite{Mac Lane}.

\subsection{Ultrafilters and ultrapowers}
\par The set of ultrafilters $\mathfrak u$ over $X$ is denoted by $\scc X$. The elements $x\in X$ are identified with the principal ultrafilters $\{S\subseteq X: x\in S\}$ generated by them; thus we assume that $X\subseteq \scc X$ and denote the natural injection from $X$ into $\scc X$ by~$\mathrm{id}$. As a rule (see, e.g., \cite{Comfort,HS}), $\scc X$ is considered together with the topology generated by the clopen subbase consisting of the sets $\{\mathfrak u\in \scc X: A\in \mathfrak u\}$, $A\subseteq X$. It is well known that $\scc X$ is the \v{C}ech--Stone compactification of $X$ (viewed as a discrete topological space). The latter means that $X$ is dense in $\scc X$, and for any (trivially continuous) map $F$ from $X$ into a compact Hausdorff space $K$ there exists a continuous map $\widetilde F: \scc X\to K$ such that the following diagram commutes:
$$
\xymatrix{
	\scc X\ar[rrd]^{\widetilde F}&&
	\\
	X\ar[rr]^{F}\ar[u]^{\mathrm{id}}&&K
}
$$ 
Model-theoretic generalizations of this fact can be found in \cite{Saveliev1,Saveliev2,PoliakovSaveliev1}. 
\par For each set $M$ and ultrafilter $\mathfrak u$ over $X$, the \textit{ultrapower} $\prod_\mathfrak u M$ (of $M$ w.r.t.  $\mathfrak u$) is defined as the quotient set of $M^X$ by the equivalence relation $\approx_\mathfrak u$: for any $f, g: X\to M$
$$
f\approx_\mathfrak u g\Leftrightarrow \{x\in X: f(x)=g(x)\}\in \mathfrak u.
$$
The equivalence class of $f: X\to M$ w.r.t. $\approx_\mathfrak u$ is denoted by $f_\mathfrak u$. For any model $\mathfrak M$ of signature $\sigma$ with the universe $M$, the set $\prod_\mathfrak u M$ is canonically enriched to a model $\prod_\mathfrak u\mathfrak M$ of the same signature $\sigma$: for any $n$-ary predicate symbol from $\sigma$ and elements $f^1_\mathfrak u, f^2_\mathfrak u, \ldots, f^n_\mathfrak u$ of  $\prod_\mathfrak u M$,
$$
\prod_\mathfrak u\mathfrak M\models P(f^1_\mathfrak u, f^2_\mathfrak u, \ldots, f^n_\mathfrak u)\Leftrightarrow \{\,x\in X: \mathfrak M\models P(f^1(x), f^2(x), \ldots, f^n(x))\,\}\in \mathfrak u
$$
(as stated above, we restrict ourselves to signatures without function symbols). The model $\prod_\mathfrak u\mathfrak M$ is called the \textit{ultrapower} of $\mathfrak M$ (w.r.t. $\mathfrak u$).
\par The construction of the ultrapower (as a special case of the ultraproduct construction) was introduced in \cite{Los} (see also \cite{KC}). It is well known that every model $\mathfrak M$ elementarily embeds into its ultrapower $\prod_\mathfrak u\mathfrak M$, and the elementary embedding can be realized by the \textit{diagonal function} (\textit{diagonal embedding}) $d$, which is defined as follows: for each $x\in M$
$$
d(x)=\{(y, x): y\in X\}_{\mathfrak u}.
$$

\subsection{Ultralimits}
\par In this section the symbol $\leq$ denotes the standard order on the class of ordinals.
\begin{definition}\label{df1: chain of ultrapowers}
	Let $\alpha$ be a positive ordinal. For each set $M$ and ultrafilter $\mathfrak u$ (over $X$) an \textit{$\alpha$-chain of ultrapowers} (of $M$ w.r.t.~$\mathfrak u$) is a direct system 
	$D=\bigl(\{M_\beta\}_{\beta<\alpha},\{f_{\gamma\beta}\}_{\gamma\leq\beta<\alpha}\bigr)$
	over $(\alpha,\leq)$ such that $M_0=M$, and for each ordinal $\beta<\alpha$:
	\begin{enumerate}
		\item if $\beta=\gamma+1$, then $M_\beta=\prod_{\mathfrak u}M_\gamma$;
		\item if $\beta$ is a limit ordinal, then
		\begin{enumerate}
			\item $M_\beta=\lim D_\beta$, where
			$D_\beta=\bigl(\{M_\gamma\}_{\gamma<\beta},
			\{f_{\delta\gamma}\}_{\delta\leq\gamma<\beta}\bigr)$,
			\item for each $\gamma<\beta$ the function $f_{\gamma\beta}$ is the canonical map.
		\end{enumerate}
		\end{enumerate}
\end{definition}

Let $\sigma$ be a signature (without function symbols), and let $\mathfrak M$ be a model of~$\sigma$ with the universe $M$.
The $\mathfrak M$-\textit{enrichment} of an $\alpha$-chain 	$D=\bigl(\{M_\beta\}_{\beta<\alpha},\{f_{\gamma\beta}\}_{\gamma\leq\beta<\alpha}\bigr)$ of $M$ w.r.t. $\mathfrak u$ is the direct
system of models
$D^{\mathfrak M}=\bigl(\{\mathfrak M_\beta\}_{\beta<\alpha},
\{f_{\gamma\beta}\}_{\gamma\leq\beta<\alpha}\bigr)$, where
\begin{enumerate}
	\item $\mathfrak M_0=\mathfrak M$ and
	\item for any ordinal $\beta$, $0<\beta<\alpha$, the universe $\mathfrak M_\beta$ is $M_\beta$, and non-logical symbols of $\sigma$
	are interpreted in $\mathfrak M_\beta$ in the canonical way: if $\beta=\gamma+1$, as in the
	ultrapower, and if $\beta$ is a limit ordinal, as in the direct limit.
\end{enumerate}

\par Let $D=\bigl(\{M_\beta\}_{\beta<\alpha},\{f_{\gamma\beta}\}_{\gamma\leq\beta<\alpha}\bigr)$ be an $\alpha$-chain of ultrapowers of $M$ w.r.t. $\mathfrak u$. It is easy to see that if all functions $f_{\gamma(\gamma+1)}$, $\gamma+1<\alpha$, are diagonal embeddings, then for each model $\mathfrak M$ with the universe $M$ the model $\mathfrak M_\beta$, $\beta<\alpha$, is the ultralimit of the model $\mathfrak M$ in the sense of \cite{Kochen1961}. Consequently, all such $\alpha$-chains $D$ satisfy the condition: for any model $\mathfrak M$ with the universe~$M$
\begin{enumerate}
	\item[3.] 	$
	D^\mathfrak M \text{\, is a direct system of elementary embeddings}
	$.
\end{enumerate}
However, this is not the only case in which condition 3 holds. First, it is satisfied by the $\alpha$-chains arising in the definition of the \textit{skewed ultralimit} from \cite{PolyakovSaveliev2025}. \par Second, starting from the construction of the ultralimit in the sense of \cite{Kochen1961}, we can construct $\omega$-chains of ultrapowers satisfying condition 3 by replacing, at finite steps, diagonal embeddings by (in some sense) no less natural maps (which leads to alternative constructions of ultralimits of rank $\omega$). 
\par For this we shall need the following facts. Recall that the $n$-fold application of the ultrapower operation w.r.t. ultrafilters $\mathfrak u_1$, $\mathfrak u_2$, \dots, $\mathfrak u_n$ can, up to isomorphism, be replaced by a single ultrapower w.r.t. the ultrafilter $\mathfrak u_1\otimes\mathfrak u_2\otimes \dots\otimes\mathfrak u_n$, where $\otimes$ is the tensor (Fubini) product of ultrafilters (see \cite{FMS} or \cite{KC}). In particular, for any ultrafilter $\mathfrak u$, set $M$, and finite ordinal $n\geq 1$ there exists a bijection
$$
\iota_{M,n}^{\mathfrak u}:\underbrace{\prod_{\mathfrak u}\ldots\prod_{\mathfrak u}}_{n}M\,\,\,\,\,\, 
\to
\prod_{\underbrace{\mathfrak u\otimes\ldots\otimes\mathfrak u}_{n}}M,
$$
which is an isomorphism for any model $\mathfrak M$ with the universe $M$. In obvious cases we shall omit the indices $M$ and $\mathfrak u$, i.e., we shall write $\iota_n$ instead of $\iota_{M,n}^{\mathfrak u}$. 
\par Next, it is easy to see that for any sets $X$, ultrafilters $\mathfrak u\in \scc X$, and finite ordinals $n\geq 1$, $k\leq n$, we have
$$
\widetilde\pi^n_{-k}\bigl(\mathfrak u^{n+1}\bigr)
=
\mathfrak u^{n},
$$
where for each positive finite ordinal $m$ $$\mathfrak u^ m:=\underbrace{\mathfrak u\otimes\ldots\otimes\mathfrak u}_{m},$$ and $\pi^n_{-k}$ is the projection from $X^{n+1}$ onto $X^n$ deleting the $k$-th element of an $n$-tuple $(x_0, x_1, \ldots, x_n)$:
$$\pi^n_{-k}(x_0, x_1, \ldots, x_n)=(x_0, x_1, \ldots, x_{k-1}, x_{k+1}, \ldots, x_n).$$
\par Finally, recall that, as shown in \cite{Blass,Blass 1970}, for any sets $X$, $Y$, $M$, ultrafilters $\mathfrak u\in\scc X$, $\mathfrak v\in\scc Y$, and a function $f\colon X\to Y$ satisfying  $\widetilde f(\mathfrak u)=\mathfrak v$,
the map $f^\ast_M\colon\prod_{\mathfrak v}M\to\prod_{\mathfrak u}M$
given by letting $$f^\ast_M(g_{\mathfrak v})=(g\circ f)_{\mathfrak u},$$ is an
elementary embedding for any algebraic model with the universe
$M$. In obvious cases we shall omit the index $M$, i.e., we shall write $f^\ast$ instead of $f^\ast_M$.
\par Let $G=\{g_n\}_{0<n<\omega}$ be a family of functions $g_n: X^{n+1}\to X^n$ for which $$\widetilde g\bigl(\mathfrak u^{n+1}\bigr)
=
\mathfrak u^{n}.$$
We say that an $\omega$-chain $D=\bigl(\{M_n\}_{n<\omega},\{f_{mn}\}_{m\leq n<\alpha\omega}\bigr)$ of ultrapowers of $M$ w.r.t. $\mathfrak u\in \scc X$ is \textit{generated} by the family $G$ if 
\begin{enumerate}
	\item $f_{01}$ is the diagonal embedding and
	\item $f_{n(n+1)}=\iota_{n+1}^{-1}\circ g_n^\ast\circ\iota_{n}$ for all positive $n<\omega$
\end{enumerate}
(in the case $m+1<n<\omega$ we have by definition: $f_{mn}=f_{(n-1)n}\circ \ldots \circ f_{(m+1)(m+2)}\circ f_{m(m+1)}$).
\par From the above facts it follows that any $\omega$-chain of ultrapowers $D$ generated by the family of projections $\{\pi^n_{-k_n}\}_{0<n<\omega}$, where $\{k_n\}_{n<\omega}$ is an arbitrary sequence of finite ordinals with  $k_n\leq n$, satisfies condition 3. Thus we can obtain a continuum of $\omega$-chains $D$ of ultrapowers of $M$ w.r.t. $\mathfrak u$ that satisfy condition 3, and, as a consequence, a continuum of formally distinct natural modifications $\lim D^\mathfrak M$  of ultrapowers of $\mathfrak M$ of rank $\omega$ w.r.t.~$\mathfrak u$ (the question of the cardinality of the set of isomorphism classes of such modifications is discussed in Section 4).
\begin{remark}~\\
 (1) It can be shown that the ``standard'' ultralimit of rank $\omega$ can be obtained as $\lim D^\mathfrak M$ for the $\omega$-chain $D$ generated by the family of \textit{right} projections $\{\pi^n_{-0}\}_{0<n<\omega}$:
		$$
		\pi^n_{-0}(x_0, x_1, \ldots, x_n)=(x_1, \ldots, x_n),
		$$
		and the skewed ultralimit  of rank $\omega$ can be obtained as $\lim D^\mathfrak M$ for the \mbox{$\omega$-chain}~$D$ generated by the family of \textit{left} projections $\{\pi^n_{-n}\}_{0<n<\omega}$:
		$$
		\pi^n_{-n}(x_0, x_1, \ldots, x_n)=(x_0, x_1,\ldots, x_{n-1}).
		$$
		(2) Families of the form $\{\pi^n_{-k_n}\}_{0<n<\omega}$ are suitable for forming $\omega$-chains satisfying condition 3 for \textit{any} ultrafilter $\mathfrak u$. Other examples can be obtained by using an ultrafilter $\mathfrak u$ with some special properties. For example, if $\mathfrak u\in \scc\omega$ is additively idempotent (see \cite{HS}), then the $\omega$-chain $D$ generated by the family $\{g_n\}_{0<n<\omega}$, where
		$$
		g(x_0, x_1, \ldots, x_n)=(x_0+x_1, \ldots, x_n),
		$$
		also satisfies condition 3.

\end{remark}
\par These examples motivate the following definitions, which do not depend on the particular system of maps $f_{\gamma\beta}$.
\begin{definition}\label{df3: elementary chain}
Let $\alpha$ be a positive ordinal. An $\alpha$-chain $D$ of ultrapowers of a set~$M$ w.r.t. an ultrafilter
	$\mathfrak u$ is called \textit{elementary} if $D^{\mathfrak M}$ is a direct system of elementary embeddings for any model~$\mathfrak M$ with the universe $M$.
	\end{definition}

\begin{definition}\label{df3: generalized ultralimit}
	Let $\alpha$ be a positive ordinal, $\mathfrak M$ a model with the universe $M$, and $D$ an elementary $\alpha$-chain of ultrapowers of $M$ w.r.t. $\mathfrak u$. For any ordinal $\beta<\alpha$, the model $\mathfrak M_\beta$ from the enrichment $D^{\mathfrak M}=\bigl(\{\mathfrak M_\beta\}_{\beta<\alpha},
	\{f_{\gamma\beta}\}_{\gamma\leq\beta<\alpha}\bigr)$ is called the \textit{generalized ultralimit}
	of~$\mathfrak M$ of rank $\beta$ w.r.t. $D$. 
	\par We say that a model $\mathfrak M'$ is a generalized ultralimit of the model $\mathfrak M$ of rank~$\beta$ w.r.t. an ultrafilter $\mathfrak u$ if $\mathfrak M'$ is a generalized ultralimit $\mathfrak M$ of rank $\beta$ w.r.t. some elementary $\alpha$-chain $D$ of ultrapowers of $M$ w.r.t. $\mathfrak u$.
	\par The set of all generalized ultralimits of $\mathfrak M$ of rank~$\beta$ w.r.t. $\mathfrak u$ is denoted by $\mathrm{LIM}(\mathfrak u, \beta, \mathfrak M)$.
\end{definition}

\section{Set-theoretic characterization of generalized ultralimits}
In this section we give a ``pure'' set-theoretic (i.e., containing no model-theoretic notions) characterization of generalized ultralimits w.r.t. ultrafilters $\mathfrak u\in\scc\omega$. It relies on the constructions of (1) a \textit{tower of ultrafilters}, introduced in \cite{Garcia-Ferreira 1993,Garcia-Ferreira 1994}, and (2) a \textit{Blass System}, going back to  ideas of \cite{Blass 1970,Blass}. As a corollary, we obtain a model-theoretic characterization of the Comfort preorder that is more general than the one in \cite{PolyakovSaveliev2025}. 

\subsection{Towers of ultrafilters}

A function $F\colon\omega\to\scc\omega$ is called an
\textit{embedding} if it is injective and the set $\{F(i)\}_{i<\omega}$ is (strongly) discrete, i.e., there exists a disjoint family $\{A_i\}_{i<\omega}$ of subsets of $\omega$ such that $A_i\in F(i)$ for all $i\in \omega$. The term is justified by the fact that the set of all such functions is the set of all embeddings of the topological space $\omega$ with the discrete topology into the topological space $\scc \omega$ with the natural topology.  
The set of all embeddings $F\colon\omega\to\scc\omega$ is denoted by
$\mathrm{TE}_\omega$. For more details see \cite{Comfort}.

\begin{definition}
	For an ultrafilter $\mathfrak u\in\scc\omega\setminus\omega$
	the \textit{tower of ultrafilters} $\mathrm{Tow}(\mathfrak u)$ is the
	inclusion-minimal set $\mathfrak U\subseteq \scc\omega$ satisfying the conditions:
	\begin{enumerate}
		\item the ultrafilter $\mathfrak u$ and all principal ultrafilters on $\omega$ belong to $\mathfrak U$,
		\item for each function $F\in \mathrm{TE}_\omega$: $\mathrm{ran}\, F\subseteq \mathfrak U\Rightarrow \widetilde F(\mathfrak u)\in \mathfrak U$.
	\end{enumerate}
	\end{definition}
Towers of ultrafilters were introduced by Garc\'{\i}a-Ferreira in \cite{Garcia-Ferreira 1993}. It is easy to check that our construction differs from the construction in \cite{Garcia-Ferreira 1993} only in the presence of principal ultrafilters.
\par The tower $\mathrm{Tow}(\mathfrak u)$ admits an ordinal hierarchy, i.e., it can be represented as a union of disjoint ``levels''  $\mathrm{Tow}_\alpha(\mathfrak u)$. Set:
\begin{enumerate}
	\item $\mathrm{Tow}_0(\mathfrak u)=\omega$;
	\item $\mathrm{Tow}_{<\alpha}(\mathfrak u)=
	\bigcup_{\beta<\alpha}\mathrm{Tow}_\beta(\mathfrak u)$;
	\item $\mathrm{Tow}_\alpha(\mathfrak u)$ is the set of all
	ultrafilters of the form $\widetilde F(\mathfrak u)$, where $F\in \mathrm{TE}_\omega$ and
	$$\{i<\omega: F(i)\in\mathrm{Tow}_{<\alpha}(\mathfrak u)\setminus
	\mathrm{Tow}_{<\beta}(\mathfrak u)\}\in\mathfrak u$$ for all
	$\beta<\alpha$.
\end{enumerate}

\begin{proposition} Let $\mathfrak u\in \scc\omega\setminus\omega$. Then
	$
	\mathrm{Tow}_{\omega_1}(\mathfrak u)
	=
	\emptyset
	$ and, consequently, $
	\mathrm{Tow}(\mathfrak u)
	=
	\mathrm{Tow}_{<\alpha}(\mathfrak u)
	$ for any ordinal $\alpha\geq \omega_1$.
\end{proposition}

\begin{remark}
	All ultrafilters belonging to any finite level $\mathrm{Tow}_n(\mathfrak u)$, $0<n<\omega$, are isomorphic (in the Rudin sense) to $\mathfrak u^{n}$. In contrast, each countable transfinite level $\mathrm{Tow}_\alpha(\mathfrak u)$, $\omega\leq\alpha< \omega_1$, contains a continuum of pairwise non-isomorphic ultrafilters. The Rudin--Keisler preorder $\leq_{\mathrm{RK}}$ (see \cite{Comfort} or \cite{HS}) on $\mathrm{Tow}(\mathfrak u)$ is linear (see \cite{Garcia-Ferreira 1993}); moreover, for any ordinals $\beta<\alpha<\omega_1$ and ultrafilters $\mathfrak v\in \mathrm{Tow}_\beta(\mathfrak u)$ and $\mathfrak w\in \mathrm{Tow}_\alpha(\mathfrak u)$ the strict inequality $\mathfrak v<_{\mathrm{RK}}\mathfrak w$ holds (whence it follows that distinct levels have empty intersection). 
\end{remark}

\subsection{Blass Systems}

For functions $f,g\in X^Y$ and an ultrafilter $\mathfrak v\in\scc Y$
we have $f_{\mathfrak v}=g_{\mathfrak v}\Rightarrow
\widetilde f(\mathfrak v)=\widetilde g(\mathfrak v)$. For
$\mathfrak u\in\scc X$, $\mathfrak v\in\scc Y$ set
$$
\Phi(\mathfrak u,\mathfrak v):=
\{f_{\mathfrak v}: f\in X^Y \wedge \widetilde f(\mathfrak v)=\mathfrak u\}.
$$
For $f_{\mathfrak v}\in\Phi(\mathfrak u,\mathfrak v)$ and
$g_{\mathfrak w}\in\Phi(\mathfrak v,\mathfrak w)$ define
$f_{\mathfrak v}\circ g_{\mathfrak w}:=(f\circ g)_{\mathfrak w}$. It is easy to show that this definition is correct (i.e., does not depend on the choice of functions $f$ and $g$ from  $f_\mathfrak v$ and $g_\mathfrak v$) and, moreover,
$f_{\mathfrak v}\circ g_{\mathfrak w}\in\Phi(\mathfrak u,\mathfrak w)$.

A pair $(I,\leq)$ is called a \textit{co-directed set} if
$(I,\leq^{-1})$ is a directed set.

\begin{definition}
	Let $U$ be a set of ultrafilters and $(U,\leq)$ a
	co-directed set. A family
	$\{b_{\mathfrak u\mathfrak v}\}_{\mathfrak u\leq\mathfrak v\in U}$
	is called a \textit{Blass System} over $(U,\leq)$ if for
	all $\mathfrak u\leq\mathfrak v\leq\mathfrak w\in U$:
	\begin{enumerate}
		\item $b_{\mathfrak u\mathfrak v}\in\Phi(\mathfrak u,\mathfrak v)$;
		\item $b_{\mathfrak u\mathfrak v}\circ b_{\mathfrak v\mathfrak w}
		=b_{\mathfrak u\mathfrak w}$.
	\end{enumerate}
\end{definition}

\begin{remark}
	For a family
	$\{b_{\mathfrak u\mathfrak v}\}_{\mathfrak u\leq\mathfrak v\in U}$
	to be a Blass System over $(U,\leq)$, it is necessary (but not
	sufficient) that the inclusion
	${\leq}\subseteq{\leq_{\mathrm{RK}}}$ holds.
\end{remark}
\par It is well known (see, e.g., \cite{Comfort} or \cite{HS}) that for any function $f:X\to X$ and ultrafilter $\mathfrak u\in \scc X$  
$$\widetilde f(\mathfrak u)=\mathfrak u\Leftrightarrow\{x\in X: f(x)=x\}\in \mathfrak u.$$ 
Therefore, for any Blass System $B=\{b_{\mathfrak u\mathfrak v}\}_{\mathfrak u\leq\mathfrak v\in U}$ the following condition holds:
\begin{enumerate}
	\item[3.] $b_{\mathfrak u\mathfrak u}=\mathrm{id}_\mathfrak u$, where $\mathrm{id}$ is the identity map. 
\end{enumerate}
\par Thus, a family $B=\{b_{\mathfrak u\mathfrak v}\}_{\mathfrak u\leq\mathfrak v\in U}$ is a Blass System over $(U,\leq)$ if and only if the pair consisting of the set $U$ and the family of singletons $\{b_{\mathfrak u\mathfrak v}\}_{\mathfrak u\leq \mathfrak v\in U}$ is a directed preorder subcategory of the category of ultrafilters considered by Blass in \cite{Blass 1970}.

\par For each class $f_\mathfrak v\in \Phi(\mathfrak u,\mathfrak v)$ and set $M$ put $$(f_\mathfrak v)^\ast_M=f^\ast_M.$$ It is easy to show that this definition is correct, i.e., does not depend on the choice of the function $f\in f_\mathfrak v$. 

\par Let $B=\{b_{\mathfrak u\mathfrak v}\}$ be a Blass System over
$(U,\leq)$. For a model $\mathfrak M$ with the universe $M$ denote 
$$B_{\mathfrak M}:=\bigl(\{\mathfrak M_{\mathfrak u}\}_{\mathfrak u\in U},
\{f_{\mathfrak u\mathfrak v}\}_{\mathfrak u\leq\mathfrak v\in U}\bigr),$$
where $\mathfrak M_{\mathfrak u}=\prod_{\mathfrak u}\mathfrak M$ and
$f_{\mathfrak u\mathfrak v}=(b_{\mathfrak u\mathfrak v})^\ast_M$.

\par From the results of \cite{Blass 1970} the following assertion follows.
\begin{proposition}
	Let $B$ be a Blass System over a co-directed set
	$(U,\leq)$. Then for any model $\mathfrak M$ the pair $B_{\mathfrak M}$ is a direct
	system of elementary embeddings over the directed set
	$(U,\leq^{-1})$.
\end{proposition}

\subsection{Main theorem and corollary}
We define a special class of Blass Systems, which we shall call Tower Blass Systems.
\begin{definition}
	Let $\mathfrak u\in\scc\omega\setminus\omega$. A Blass System
	$B=\{b_{\mathfrak u\mathfrak v}\}_{\mathfrak u\leq\mathfrak v\in
		U}$ over a co-directed set
	$(U,\leq)$ will be called a \textit{Tower Blass System} (abbreviated T.~B.~S.) of rank $\alpha$ w.r.t. $\mathfrak u$ if $U=\mathrm{Tow}_{<\alpha}(\mathfrak u)$ and
for each positive ordinal
	$\beta<\alpha$:
	\begin{enumerate}
		\item $(\mathrm{Tow}_\beta(\mathfrak u),\leq)$ is a co-directed
		set;
		\item for any $F,G\in \mathrm{TE}_\omega$ and
		$\mathfrak v=\widetilde F(\mathfrak u),\mathfrak w=\widetilde G(\mathfrak u)\in
		\mathrm{Tow}_\beta(\mathfrak u)$:
		\begin{enumerate}
			\item $\mathfrak v\leq\mathfrak w\Leftrightarrow
			\{i\in\omega: F(i)\leq G(i)\}\in\mathfrak u$;
			\item if $\mathfrak v\leq\mathfrak w$, then there exists
			$X\in\mathfrak u$ such that for all $i\in X$ any two
			functions $e\in b_{\mathfrak v\mathfrak w}$ and
			$e_i\in b_{F(i)G(i)}$ coincide on some element of the
			ultrafilter $G(i)$.
		\end{enumerate}
	\end{enumerate}
\end{definition}
\begin{remark} Let $B$ be an arbitrary Blass System over $(\mathrm{Tow}_{<\alpha}, \leq)$ (in particular, a T.~B.~S.). Despite the facts that the preorder $\leq$ is necessarily included in the Rudin--Keisler preorder, and the Rudin--Keisler preorder is linear on $\mathrm{Tow}(\mathfrak u)$, the preorder $\leq$ is not necessarily linear.
\end{remark}
\par For each model $\mathfrak M$, ultrafilter $\mathfrak u\in \scc\omega\setminus \omega$, and positive ordinal $\alpha$ set 
$$
\mathrm{TBLIM}(\mathfrak u, \alpha, \mathfrak M):=\{\lim B^\mathfrak M: B \text{ is a T.~B.~S. of rank $\alpha$ w.r.t. $\mathfrak u$} \}.
$$
The following theorem asserts that the sets $\mathrm{TBLIM}(\mathfrak u, 1+\alpha, \mathfrak M)$ and $\mathrm{LIM}(\mathfrak u, \alpha, \mathfrak M)$ coincide up to isomorphism, which gives a model-theoretic characterization of generalized ultralimits.
\begin{theorem}\label{t: main}
	Let $\mathfrak u\in \scc\omega\setminus\omega$, $\mathfrak M$ a model, and $\alpha$ an ordinal. Then
	\begin{enumerate}
		\item for each model $\mathfrak M'\in\mathrm{TBLIM}(\mathfrak u, 1+\alpha, \mathfrak M)$ there exists a model $\mathfrak M''\in\mathrm{LIM}(\mathfrak u, \alpha, \mathfrak M)$ such that $\mathfrak M'\cong \mathfrak M''$;
				\item for each model $\mathfrak M''\in\mathrm{LIM}(\mathfrak u, \alpha, \mathfrak M)$ there exists a model $\mathfrak M'\in\mathrm{TBLIM}(\mathfrak u, 1+\alpha, \mathfrak M)$ such that $\mathfrak M'\cong \mathfrak M''$.
	\end{enumerate}
\end{theorem}
\par Taking into account the results of \cite{Garcia-Ferreira 1993,Garcia-Ferreira 1994} and \cite{Blass 1970,Blass}, this theorem implies the following model-theoretic characterization of the Comfort preorder $\leq_{\mathrm{C}}$ on $\scc\omega$, generalizing the main theorem of \cite{PolyakovSaveliev2025}. On the Comfort preorder see \cite{Garcia-Ferreira 1993}.

\par Denote by $\mathfrak N$ the \textit{full} (predicate) model on $\omega$: the universe of $\mathfrak N$ is $\omega$, the signature consists of symbols $s_P$ for all relations $P$ on $\omega$, and each symbol $s_P$ is interpreted by $P$.

\begin{corollary}
	Let $\mathfrak u,\mathfrak v\in\scc\omega\setminus\omega$. Then
	the following conditions are equivalent:
	\begin{enumerate}
		\item $\mathfrak u\leq_{\mathrm C}\mathfrak v$;
		\item for any model $\mathfrak M$ the model $\prod_\mathfrak u \mathfrak M$ elementarily embeds into any generalized ultralimit $\mathfrak M$ w.r.t. $\mathfrak v$ of rank $\omega_1$;
		\item for any model $\mathfrak M$ the model $\prod_\mathfrak u \mathfrak M$ elementarily embeds into some  generalized ultralimit $\mathfrak M$ w.r.t. $\mathfrak v$ of rank $\omega_1$;
		\item the model $\prod_\mathfrak u \mathfrak N$ elementarily embeds into any generalized ultralimit of the model~$\mathfrak N$  generalized ultralimit $\mathfrak M$ w.r.t. $\mathfrak v$ of rank $\omega_1$;
		\item the model $\prod_\mathfrak u \mathfrak N$ elementarily embeds into some generalized ultralimit of the model $\mathfrak N$  generalized ultralimit $\mathfrak M$ w.r.t. $\mathfrak v$ of rank $\omega_1$.
	\end{enumerate}
\end{corollary}

\section{Structure of the set of generalized ultralimits of rank $\omega$}

Obviously, all generalized ultralimits of $\mathfrak M$ (of any ranks $\alpha$ and w.r.t. any ultrafilters $\mathfrak u$) are elementarily equivalent; moreover, for each model $\mathfrak M$, ultrafilter $\mathfrak u$, and finite ordinal $n$ there exists exactly one generalized ultralimit of $\mathfrak M$ (of rank $n$ w.r.t. $\mathfrak u$). A natural question: are there ``sufficiently many''
pairwise non-isomorphic generalized ultralimits of $\mathfrak M$ of transfinite rank $\alpha$ (w.r.t. a fixed ultrafilter $\mathfrak u$)? It turns out that in the general case the answer is positive. This follows from the following result, which gives an explicit description of the structure of $\mathrm{LIM}(\mathfrak u, \omega, \mathfrak N)$ for a selective ultrafilter~$\mathfrak u$.
\par A non-principal ultrafilter $\mathfrak u\in \scc\omega$ is called \textit{selective} if for any function $f:\omega\to\omega$ one of the two conditions holds: (1) $f$ is constant on some element of $\mathfrak u$, or (2) $f$ is injective on some element of $\mathfrak u$. Numerous characterizations of selective ultrafilters can be found in \cite{Comfort}, as well as in \cite{Polyakov Ramsey uf,Mir Poliakov}.
\par Recall that the set of all ultrapowers of the model
$\mathfrak M$ of rank $\alpha$ w.r.t. $\mathfrak u$ is denoted by  $\mathrm{LIM}(\mathfrak u,\alpha,\mathfrak M)$. The quotient set of $\mathrm{LIM}(\mathfrak u,\alpha,\mathfrak M)$ by the isomorphism relation will, for brevity, be denoted by $\mathrm{LIM}^\ast(\mathfrak u,\alpha,\mathfrak M)$. The elementary embedding relation on $\mathrm{LIM}(\mathfrak u,\alpha,\mathfrak M)$ is denoted by $\preccurlyeq$. The natural extension of $\preccurlyeq$ to $\mathrm{LIM}^\ast(\mathfrak u,\alpha,\mathfrak M)$ will be denoted by the same symbol.
\par The set of all linear orders on a set $X$ is denoted by  $\mathrm{LIN}(X)$. The quotient set of $\mathrm{LIN}(X)$ by the isomorphism relation will, for brevity, be denoted by $\mathrm{LIN}^\ast(X)$. The embedding relation on $\mathrm{LIN}(X)$ is denoted by $\sqsubseteq$. The natural extension of $\sqsubseteq$ to $\mathrm{LIN}^\ast(X)$ will be denoted by the same symbol.

\begin{theorem}
	Let $\mathfrak u$ be a selective ultrafilter on $\omega$. Then
	the preordered sets
	$(\mathrm{LIM}^\ast(\mathfrak u,\omega,\mathfrak N),\preccurlyeq)$ and
	$(\mathrm{LIN}^\ast(\omega),\sqsubseteq)$ are isomorphic.
\end{theorem}
\par Countable linear orders are described in detail in \cite{Orders}. Using this description, we obtain the following assertion.
\begin{corollary} Let $\mathfrak u\in \scc \omega$ be a selective ultrafilter. Then the set $\mathrm{LIM}^\ast(\mathfrak u,\omega,\mathfrak N)$ with the elementary embedding relation contains:
	\begin{enumerate}
		\item a continuum of pairwise non-isomorphic models;
		\item non-isomorphic models that elementarily embed into each
		other;
		\item strictly increasing $\omega_1$-chains;
		\item exactly two \textup{(}up to isomorphism\textup{)} ``minimal'' models, i.e., models $\mathfrak M$ satisfying the condition: $\mathfrak M'\preccurlyeq \mathfrak M\Rightarrow \mathfrak M'\cong \mathfrak M$ for all $\mathfrak M'\in \mathrm{LIM}(\mathfrak u,\omega,\mathfrak N)$. Moreover, every $\mathfrak M \in \mathrm{LIM}(\mathfrak u,\omega,\mathfrak N)$ contains an elementary submodel isomorphic to one of these models. In addition, it can be shown that one of them is isomorphic to the standard ultralimit and the other to the skew ultralimit of $\mathfrak N$;
		\item any finite number of models pairwise not elementarily embeddable into each other.
	\end{enumerate}
	Moreover, the elementary embedding relation on
	$\mathrm{LIM}(\mathfrak u,\omega,\mathfrak N)$ is a
	\textup{well-quasi-ordering} \textup{(wqo)}: any countable set of models from
	$\mathrm{LIM}(\mathfrak u,\omega,\mathfrak N)$ contains two models, one of which elementarily embeds into
	the other. 
\end{corollary}
The last fact follows from Laver's theorem \cite{Laver}.

\end{document}